\documentclass[11pt,reqno]{amsart}
\usepackage[a4paper,margin=28mm]{geometry}
\usepackage[T1]{fontenc}
\usepackage{lmodern,amsmath,amssymb,amsthm,microtype}
\usepackage[colorlinks=true,linkcolor=blue,citecolor=blue,urlcolor=blue]{hyperref}
\newtheorem{theorem}{Theorem}[section]
\newtheorem{lemma}[theorem]{Lemma}
\newtheorem{proposition}[theorem]{Proposition}

\theoremstyle{remark}

\numberwithin{equation}{section}
\DeclareMathOperator{\Aut}{Aut}
\DeclareMathOperator{\Stab}{Stab}
\DeclareMathOperator{\Fix}{Fix}
\DeclareMathOperator{\Deck}{Deck}
\DeclareMathOperator{\im}{im}
\DeclareMathOperator{\ab}{ab}
\newcommand{\Z}{\mathbb Z}
\newcommand{\Q}{\mathbb Q}
\newcommand{\R}{\mathbb R}
\newcommand{\Fp}{\mathbb F_p}
\title[Finite regular covers]{Finite regular covers with prescribed automorphism groups}
\author{Pablo Spiga}
\address{Dipartimento di Matematica e Applicazioni,
Universit\`a degli Studi di Milano-Bicocca, Milano, Italy}
\email{pablo.spiga@unimib.it}
\date{}
\begin{document}
\begin{abstract}
Let $\Gamma$ be a finite connected graph without semiedges,
with minimum valency at least two and cycle rank at least two.
We prove that, for every subgroup $G\leq\Aut(\Gamma)$ and every
odd prime $p$, there exists a finite connected regular cover
$Y\to\Gamma$ whose covering transformation group is a $p$-group
and whose  automorphism group is precisely the lift of $G$.
\end{abstract}
\maketitle

\section{Introduction}\label{sec:introduction}

Given a finite connected graph $\Gamma$ and a subgroup
$G\leq\Aut(\Gamma)$, we seek a finite regular cover whose 
automorphism group is precisely the  lift of $G$. Thus every
element of $G$ must lift, and every automorphism of the covering
graph must project to an element of $G$.
In~\cite[Theorem~6]{PS}, we constructed covers for which $G$ is
exactly the group that lifts, assuming that $\Aut(\Gamma)$ acts
faithfully on the first homology group $H_1(\Gamma;\Z)$. The full-automorphism conclusion
was obtained in~\cite[Theorem~9]{PS} for arc-transitive actions
on graphs of valency at least three satisfying an additional
local-action hypothesis. Our main result removes these
restrictions on the action of $G$.

Throughout, loops and parallel edges are allowed. For a finite
connected graph $B$ without semiedges, write
$\beta(B)=|E(B)|-|V(B)|+1$ for its cycle rank.
The remaining terminology and conventions are collected in
Section~\ref{sec:preliminaries}.

\begin{theorem}\label{thm:main}
Let $\Gamma$ be a finite connected graph without semiedges,
with minimum valency at least two and $\beta(\Gamma)\geq2$. For every
$G\leq\Aut(\Gamma)$ and every odd prime $p$, there exists a finite
connected regular cover $Y\to\Gamma$ whose covering transformation
group is a $p$-group and whose automorphism group is precisely
the lift of $G$.
\end{theorem}
Equivalently, the cover $q:Y\to\Gamma$ can be chosen so that,
writing $E=\Deck(q)$ for the group of covering transformations, every $\alpha\in\Aut(Y)$ induces a unique
element $\pi(\alpha)\in G$ satisfying
$q(y^\alpha)=q(y)^{\pi(\alpha)}$ for every vertex or dart $y$ of $Y$.
The resulting homomorphism $\pi:\Aut(Y)\to G$ is surjective
and has kernel $E$. Thus $E$ is a finite $p$-group, normal in
$\Aut(Y)$, and we have the exact sequence
\begin{equation*}
1\longrightarrow E\longrightarrow\Aut(Y)
 \overset{\pi}{\longrightarrow}G\longrightarrow1.
\end{equation*}
Moreover, $E$ acts regularly on each vertex fibre, and $q$
identifies the quotient graph $Y/E$ with $\Gamma$.

For a finite connected graph $\Gamma$ without semiedges, the
conditions of minimum valency at least two and
$\beta(\Gamma)\geq2$ are equivalent to requiring that $\Gamma$
has minimum valency at least two and is not a cycle.
Indeed,
\[
\beta(\Gamma)
=1+\frac12\sum_{v\in V(\Gamma)}\bigl(\operatorname{val}(v)-2\bigr),
\]
where $\operatorname{val}(v)$ denotes the valency of $v$.
If every vertex has valency at least two, then
$\beta(\Gamma)=1$ precisely when every vertex has valency two.
By connectivity, this occurs precisely when $\Gamma$ is a cycle,
including the cases of a single loop or two parallel edges.

The following result on maximal abelian covers is an ingredient
in the proof of Theorem~\ref{thm:main} and is of independent
interest. For a connected graph $B$, its maximal abelian cover
corresponds to the commutator subgroup of the fundamental group $\pi_1(B)$ of $B$.

\begin{theorem}\label{thm:maximal}
Let $B$ be a finite connected graph without semiedges. Suppose
that $B$ is bridgeless and $\beta(B)\geq2$, and let $q:Z\to B$
be its maximal abelian cover, with covering group
$\Lambda=H_1(B;\Z)$. Then every automorphism of $Z$ projects
to $B$ and every automorphism of $B$ lifts to $Z$, that is, $\Lambda\trianglelefteq\Aut(Z)$ and $\Aut(Z)/\Lambda\cong\Aut(B)$.
\end{theorem}

\section{Preliminaries}\label{sec:preliminaries}

Graphs are connected and have no semiedges unless explicitly
stated; loops and parallel edges are allowed. The definitions
below also specify the conventions and notations.

\subsection{Graphs}\label{subsec:graphs}

A \textit{\textbf{graph}} $B$ consists of a \textit{\textbf{vertex set}}
$V(B)$, a \textit{\textbf{dart set}} $D(B)$,
a map $t_B:D(B)\to V(B)$, and an involution
$\iota_B:D(B)\to D(B)$. The involution is allowed to have fixed
points. For a dart $d$, write
$d^{-1}=\iota_B(d)$,
$\mathrm{tail}(d)=t_B(d)$,
$\mathrm{head}(d)=t_B(d^{-1})$.
Thus $d^{-1}$ is the \textit{\textbf{reverse}} of $d$, and its
\textit{\textbf{tail}} and \textit{\textbf{head}} are its initial
and terminal vertices. The graph is \textit{\textbf{finite}} if both
$V(B)$ and $D(B)$ are finite.

An \textit{\textbf{edge}} is an orbit of $\iota_B$ on $D(B)$; the set of edges is
denoted by $E(B)$. An edge consisting of two distinct darts
$d,d^{-1}$ is an \textit{\textbf{ordinary edge}}, with endpoints
$\mathrm{tail}(d)$ and $\mathrm{head}(d)$. It is a \textit{\textbf{loop}} if these
endpoints coincide. An edge consisting of a single dart
$d=d^{-1}$ is a \textit{\textbf{semiedge}}, incident with $t_B(d)$. Distinct
ordinary edges are \textit{\textbf{parallel}} if they have the same unordered
pair of endpoints. 

For $v\in V(B)$, put
$D_B(v)=\{d\in D(B):t_B(d)=v\}$.
The \textit{\textbf{valency}} of $v$ is $|D_B(v)|$. Consequently, a loop contributes
two to the valency of its vertex, whereas a semiedge contributes
one.

A \textit{\textbf{walk}} of \textit{\textbf{length}} $k\geq1$ is a sequence of darts
$d_1,\ldots,d_k$ satisfying
$\mathrm{head}(d_i)=\mathrm{tail}(d_{i+1})$ for $1\leq i<k$.
Its initial and terminal vertices are $\mathrm{tail}(d_1)$
and $\mathrm{head}(d_k)$, respectively. We also allow a walk of
length zero at any vertex. A walk is \textit{\textbf{closed}} if its initial and
terminal vertices coincide. Its \textit{\textbf{reverse}} is
$d_k^{-1},\ldots,d_1^{-1}$, and it is \textit{\textbf{nonbacktracking}} if
$d_{i+1}\neq d_i^{-1}$ for $1\leq i<k$. The graph is \textit{\textbf{connected}}
if any two vertices are joined by a walk.

In a graph without semiedges, a \textit{\textbf{cycle}} is a closed walk of positive
length with distinct edges and no repeated vertices except for
the equality of its initial and terminal vertices. Thus a loop
forms a cycle of length one, and two parallel edges form a cycle
of length two. A \textit{\textbf{bridge}} is an edge whose deletion increases the
number of connected components; deleting an edge removes its
darts and retains all vertices. A graph is \textit{\textbf{bridgeless}} if it has
no bridges. For a finite connected graph without semiedges, its
\textit{\textbf{cycle rank}} is
\begin{equation}\label{eq:cyclerank}
\beta(B)=|E(B)|-|V(B)|+1,
\end{equation}
that is, $\beta(B)$ is the rank of the free abelian group $H_1(B;\Z)$, see Section~\ref{subsec:chains}.

\subsection{Actions and coverings}\label{subsec:coverings}

A \textit{\textbf{morphism}} $f:X\to B$ consists of maps
$f_V:V(X)\to V(B)$ and $f_D:D(X)\to D(B)$ satisfying
$f_V(t_X(d))=t_B(f_D(d))$ and
$f_D(d^{-1})=f_D(d)^{-1}$, for every $d\in D(X)$.
We usually write $f$ for both maps. An \textit{\textbf{isomorphism}} is a morphism
for which both maps are bijective. The \textit{\textbf{automorphism group}}
$\operatorname{Aut}(B)$ consists of the isomorphisms from $B$
to itself. All group actions are written on the right, using
superscripts, so that
$(x^g)^h=x^{gh}$.
Thus products of automorphisms are applied from left to right.
For a subset $S$ of a set on which a group acts, write
$S^g=\{x^g:x\in S\}$, and write $x^J=\{x^j:j\in J\}$
for the orbit of $x$ under a subgroup $J$.

For a subgroup $J$ of a group $A$, its
\textit{\textbf{normalizer}} and \textit{\textbf{centralizer}} are
\[
{\bf N}_A(J)=\{a\in A:J^a=J\},\qquad
{\bf C}_A(J)=\{a\in A:j^a=j\text{ for every }j\in J\}.
\]
If $A$ acts on a set $\Omega$ and $S\subseteq\Omega$, write
\[
\Fix_A(S)=\{a\in A:s^a=s\text{ for every }s\in S\},
\qquad
\Stab_A(S)=\{a\in A:S^a=S\}
\]
for the \textit{\textbf{pointwise stabilizer}} and
\textit{\textbf{setwise stabilizer}} of $S$, respectively.
For a linear action on a vector space $V$, the
\textit{\textbf{fixed space}} of $J\leq A$ is
$V^J=\{v\in V:v^j=v\text{ for every }j\in J\}$.

For $J\leq\operatorname{Aut}(X)$, the \textit{\textbf{quotient graph}} $X/J$ has
the $J$-orbits on $V(X)$ and $D(X)$ as its vertices and darts.
Writing $x^J$ and $d^J$ for these orbits, its structure maps are
\[
t_{X/J}(d^J)=t_X(d)^J,
\qquad
(d^J)^{-1}=(d^{-1})^J.
\]
In particular, an ordinary edge can give a semiedge in the
quotient if some element of $J$ interchanges its two darts.

A \textit{\textbf{covering}} is a surjective graph morphism that induces
a bijection on the darts leaving each vertex. For a covering 
$q:X\to B$, an automorphism $\widetilde a$ of $X$ is a
\textit{\textbf{lift}} of $a\in\Aut(B)$ if
$q(x^{\widetilde a})=q(x)^a$,
for every vertex or dart $x$ of $X$.
The \textit{\textbf{group of covering transformations}} is
\[
\Deck(q)=\{\alpha\in\Aut(X):q(x^\alpha)=q(x)
\text{ for every vertex or dart }x\text{ of }X\}.
\]
In other words, the elements of $\Deck(q)$ are the automorphisms of $X$ lifting the identity automorphism of $B$.
The cover is \textit{\textbf{regular}}
if this group acts transitively on each vertex fibre. The \textit{\textbf{lift}}
of a subgroup of $\Aut(B)$ consists of all lifts of its elements.

\subsection{Chains, cycle spaces and scalar products}\label{subsec:chains}

In this subsection, $B$ is a finite graph. Let $K$ be $\Z$, $\Q$, $\R$,
or the prime field $\Fp=\Z/p\Z$,
where $p$ is prime.
Fix one orientation of each edge of $B$. Let $C_1(B;K)$
be the free $K$-module on these oriented edges, with the reverse
orientation identified with the negative of a basis vector.
Let $C_0(B;K)$ be the free $K$-module with basis
$\{\delta_v:v\in V(B)\}$. Thus $\delta_v$ is the vector whose
coefficient is $1$ at $v$ and $0$ at every other vertex; it is also
viewed as the corresponding $K$-valued function on $V(B)$.
An element of $C_1(B;\Z)$ is an
\textit{\textbf{integral chain}}: it assigns an integer coefficient
to each chosen oriented edge.
For $S\subseteq V(B)$, write $\mathbf1_S=\sum_{v\in S}\delta_v$
for its \textit{\textbf{indicator function}}.
The \textit{\textbf{boundary map}}
$\partial:C_1(B;K)\to C_0(B;K)$ is the linear function given by
$\partial e=\delta_{\mathrm{head}(e)}-\delta_{\mathrm{tail}(e)}$.
Set $H_1(B;K)=\ker\partial$; when $K$ is a field, this is the
\textit{\textbf{cycle space}} of $B$.
Let $E^+(B)$ denote the chosen set of oriented edges, containing
one dart from each pair $\{d,d^{-1}\}$. A vector
\[
c=\sum_{e\in E^+(B)}c_e e\in C_1(B;K)
\]
can also be regarded as a function on all darts by setting $c(e)=c_e$ and $c(e^{-1})=-c_e$, for every $e\in E^+(B)$.
We use the same symbol $c$ for the vector and this function.
The coefficient of $\delta_v$ in $\partial c$ is
\[
-\sum_{\substack{d\in D(B)\\ \mathrm{tail}(d)=v}}c(d).
\]
Consequently, $c$ belongs to $H_1(B;K)=\ker\partial$ precisely
when the sum of its values on the darts leaving each vertex
is zero.

An automorphism $a\in\Aut(B)$ permutes the darts and therefore
acts on their coefficient functions on the right by
$c^a(d)=c(d^{a^{-1}})$.
Thus $(c^a)^b=c^{ab}$, for every $a,b\in\Aut(B)$.
On $C_0(B;K)$, put $(\delta_v)^a=\delta_{v^a}$; then
$\partial(c^a)=(\partial c)^a$.
In particular, this defines an  action of $\mathrm{Aut}(B)$ on $H_1(B;K)$.

For a walk $\gamma=(d_1,\ldots,d_k)$, let $n_\gamma(d)$ be
the number of times the dart $d$ occurs in the walk. Its
\textit{\textbf{integral edge chain}} is
\begin{equation}\label{eq:edgechain}
c_\gamma=
\sum_{e\in E^+(B)}
\bigl(n_\gamma(e)-n_\gamma(e^{-1})\bigr)e
\in C_1(B;\Z).
\end{equation}
Thus each traversal contributes $+1$ or $-1$ according to
whether it agrees with the chosen orientation.
If $\gamma$ starts at $u$ and ends at $v$, then
\begin{equation}\label{eq:1}
\partial c_\gamma
 =\sum_{i=1}^{k}
 \bigl(\delta_{\mathrm{head}(d_i)}
       -\delta_{\mathrm{tail}(d_i)}\bigr)
 =\delta_v-\delta_u,
\end{equation}
because consecutive terms cancel at every intermediate vertex.
In particular, the closed walk $\gamma$ determines the element $c_\gamma$ of
$H_1(B;\Z)$.
For $a\in\Aut(B)$, write $\gamma^a=(d_1^a,\ldots,d_k^a)$
for the image walk. Then $c_{\gamma^a}=(c_\gamma)^a$.

The group $H_1(B;\Z)$ is free abelian of rank $\beta(B)$.
Under the natural inclusion into $H_1(B;\R)$, it is the
\textit{\textbf{integral cycle lattice}} of $B$.

For each vertex $v$, define the \textit{\textbf{discrete gradient}}
$\partial^*:C_0(B;\R)\to C_1(B;\R)$ linearly by
\[
\partial^*\delta_v
=\sum_{\substack{e\in E^+(B)\\\mathrm{head}(e)=v}}e
 -\sum_{\substack{e\in E^+(B)\\\mathrm{tail}(e)=v}}e.
\]
Thus, for $f=\sum_v f(v)\delta_v$, the coefficient of an
oriented edge $u\to v$ in $\partial^*f$ is $f(v)-f(u)$.
Equip $C_1(B;\R)$ and $C_0(B;\R)$ with the scalar products
for which their edge and vertex bases are orthonormal. Then
\[
\langle c,\partial^*f\rangle=\langle\partial c,f\rangle,
\qquad\forall c\in C_1(B;\R),\ \forall f\in C_0(B;\R).
\]
Hence $\partial^*$ is the \textit{\textbf{adjoint}} of $\partial$,
and its matrix is the transpose of the matrix of $\partial$.

Recall $H_1(B;\R)=\ker\partial$. Its
\textit{\textbf{orthogonal complement}} is
\[
H_1(B;\R)^\perp
=\{x\in C_1(B;\R):
\langle x,h\rangle=0\text{ for every }h\in H_1(B;\R)\}.
\]
Every $x\in C_1(B;\R)$ has a unique decomposition $x=h+z$,
where $h\in H_1(B;\R)$ and $z\in H_1(B;\R)^\perp$.
The \textit{\textbf{orthogonal projection}}
$\Pi:C_1(B;\R)\to H_1(B;\R)$ is defined by $\Pi(x)=h$.
The adjoint identity gives
\begin{equation}\label{eq:orthogonal}
H_1(B;\R)^\perp=\im\partial^*.
\end{equation}
Under the natural inclusion of integral chains into real chains,
$H_1(B;\Z)=C_1(B;\Z)\cap\mathrm{H}_1(B;\R)$.

\subsection{Fundamental groups and covering subgroups}\label{subsec:fundamental}

Fix a base vertex $b\in V(B)$, and let $F=\pi_1(B,b)$ be the
\textit{\textbf{fundamental group}}, viewed as the group of closed walks based at $b$
modulo insertion or deletion of immediate backtracking. Write
$[\gamma]$ for the resulting class of a closed walk $\gamma$.
Concatenation is read from left to right, and $\gamma^{-1}$ denotes
the reverse walk. For a group $M$, write
$M'=[M,M]$ for its \textit{\textbf{commutator subgroup}}, with
$[M,M]=\langle[x,y]:x,y\in M\rangle$.
The map $[\gamma]\mapsto c_\gamma$ identifies
$F/F'$ with $H_1(B;\Z)$ (see~\eqref{eq:edgechain} for the definition of $c_\gamma$). Basepoints are suppressed when compatible
choices are understood. Connected covers with a chosen vertex above
$b$ correspond to subgroups of $F$, and regular covers correspond
to normal subgroups. More precisely, a closed walk based at $b$
lifts to a closed walk from the chosen vertex if and only if its
class belongs to the corresponding subgroup. An
automorphism lifts precisely when its induced automorphism of $F$
preserves the corresponding subgroup, up to the choice of basepoint;
for a normal subgroup this condition is independent of that choice.
For a regular cover $q:X\to B$ with covering group $N$, the full
group of automorphisms of $X$ that project is ${\bf N}_{\Aut(X)}(N)$
\cite[Lemma~1]{PS}.
We will also use the identity
\begin{equation}\label{eq:rank}
\beta(X)-1=d\bigl(\beta(B)-1\bigr)
\end{equation}
for a finite cover of \textit{\textbf{degree}} $d$, where $d$ is the cardinality of
each vertex fibre and $\beta(X),\beta(B)$ are the cycle ranks defined in~\eqref{eq:cyclerank}. 

\subsection{Abelian covers and canonical placement}\label{subsec:placement}

Let $B$ be a finite graph, fix $b\in V(B)$, and put
$F=\pi_1(B,b)$ and $\Lambda=H_1(B;\Z)=F/F'$. The \textit{\textbf{maximal abelian cover}}
$q:Z\to B$ is the cover corresponding to $F'$, with covering group
$\Lambda$. If $L\leq\Lambda$ has finite index, then $Z/L\to B$
is the finite abelian cover corresponding to $\ab^{-1}(L)$,
where $\ab:F\to\Lambda$ is the \textit{\textbf{abelianization map}}. Its covering group
is $\Lambda/L$. By the lifting criterion for abelian covers
\cite[Proposition~5.1]{MPP}, applied to the quotient homomorphism
$\Lambda\to\Lambda/L$, we have
\begin{equation}\label{eq:lifting}
a\in\Aut(B)\text{ lifts to }Z/L
\quad\Longleftrightarrow\quad L^a=L.
\end{equation}
Here $L^a$ is the image under the induced  action of $a$ on
$\Lambda=H_1(B;\Z)$.

For a prime $p$, the \textit{\textbf{mod-$p$ homology cover}}
is the cover corresponding to $F'F^p$, where
$F^p=\langle f^p:f\in F\rangle$. Equivalently, it is
$Z/p\Lambda \to B$, with covering group
$\Lambda/p\Lambda\cong H_1(B;\Fp)$.

\begin{lemma}\label{lem:walk-equivalence}
Let $q:Z\to B$ be the maximal abelian cover of a finite
connected graph $B$ without semiedges. Fix $b\in V(B)$
and $z_b\in q^{-1}(b)$. For each walk $\gamma$ starting
at $b$, let $z_\gamma$ be the endpoint of its lift from $z_b$.
Then
$z_\gamma=z_\eta$ if and only if $\gamma,\eta$ have the same endpoint and $c_\gamma=c_\eta$.
\end{lemma}

\begin{proof}
Choose a spanning tree $T$ of $B$, and let
$e_1,\ldots,e_r$ be the chosen oriented edges outside $T$.
Write $\varepsilon_1,\ldots,\varepsilon_r$ for the standard
basis of $\Z^r$.

We first describe a concrete model of $Z$. Its vertices are
the pairs $(v,m)$ with $v\in V(B)$ and $m\in\Z^r$.
For every $m\in\Z^r$, a chosen oriented tree edge $u\to v$
gives an edge from $(u,m)$ to $(v,m)$, whereas an edge
$e_i:u\to v$ outside $T$ gives an edge from $(u,m)$ to
$(v,m+\varepsilon_i)$. Reversing an edge reverses the
corresponding change of coordinates. Projection onto $B$
is a covering.

To identify this cover, for each $i$, let $\omega_i$ be the
closed walk which follows the unique path in $T$ from $b$
to the initial vertex of $e_i$, traverses $e_i$, and returns
to $b$ along $T$. Its lift from $(b,m)$ ends at
$(b,m+\varepsilon_i)$. These walks and their reverses,
together with paths in $T$, show that the covering graph
is connected. Moreover, the classes of the $\omega_i$ form
a free basis of $F=\pi_1(B,b)$. The homomorphism
$F\to\Z^r$ recording the endpoint coordinate of a lifted
closed walk sends $[\omega_i]$ to $\varepsilon_i$.
It is therefore the abelianization map, whose kernel is $F'$.
Thus this is the maximal abelian cover, and we may identify
$(b,0)$ with the prescribed vertex $z_b$.

If $\gamma$ ends at $v$, then the construction gives
\begin{equation}\label{eq:zgamma}
z_\gamma
=\bigl(v,(c_\gamma(e_1),\ldots,c_\gamma(e_r))\bigr).
\end{equation}
Here $c_\gamma(e_i)$ is the signed number of traversals
of $e_i$ by $\gamma$. Consequently, if $\gamma$ and $\eta$
have the same endpoint and $c_\gamma=c_\eta$, then
$z_\gamma=z_\eta$.

Conversely, suppose that $z_\gamma=z_\eta$. The
formula~\eqref{eq:zgamma} shows that the two walks have the same endpoint,
say $v$, and that their integral chains agree on every
edge outside $T$. Hence $c_\gamma-c_\eta$
is supported on the edges of $T$. Since both walks start
at $b$ and end at $v$, we also have
$\partial (c_\gamma-c_\eta)
=(\delta_v-\delta_b)-(\delta_v-\delta_b)=0$.
At a leaf $u$ of $T$, the coefficient of $\delta_u$ in
$\partial(c_\gamma-c_\eta)$ is, up to sign, the coefficient
of the unique tree edge incident with $u$ in
$c_\gamma-c_\eta$. Since $\partial(c_\gamma-c_\eta)=0$,
this edge coefficient is zero.
Deleting this leaf and its edge and repeating the argument
shows that every coefficient of $c_\gamma-c_\eta$ vanishes. Thus
$c_\gamma=c_\eta$, completing the proof.
\end{proof}

The proof also recalls how a spanning tree determines a free
basis of $\pi_1(B,b)$, whose generators are represented by
closed walks of length at most $2|V(B)|-1$. Their integral
edge chains form a $\Z$-basis of $H_1(B;\Z)$, with coordinates
given by signed traversals of the edges outside the tree.
These descriptions will be used in the proof of
Proposition~\ref{prop:finite}.

The \textit{\textbf{canonical placement}} is the map $\Phi:V(Z)\longrightarrow H_1(B;\R)$ defined by
\begin{equation}\label{eq:placement}
\qquad \Phi(z_\gamma)=\Pi(c_\gamma),
\end{equation}
where $\Pi:C_1(B;\R)\to H_1(B;\R)$ is the projection
defined in Subsection~\ref{subsec:chains}. The map is well defined by Lemma~\ref{lem:walk-equivalence}.

For $\lambda\in\Lambda$, choose a closed walk $\omega$ at $b$
with $c_\omega=\lambda$. By Lemma~\ref{lem:walk-equivalence},
the endpoint $z_\omega$ depends only on $\lambda$, not on the
choice of $\omega$. Since the cover is regular, there is a
unique covering transformation sending $z_b$ to $z_\omega$.
We denote this transformation also by $\lambda$. Thus the
same symbol denotes both an integral cycle and its associated
covering transformation, and
\[
z_b^\lambda=z_\omega.
\]

Let $\gamma$ be a walk starting at $b$, and write
$\omega\gamma$ for the walk obtained by first traversing
$\omega$ and then $\gamma$. The covering transformation
$\lambda$ preserves the projection to $B$, so it sends the
lift of $\gamma$ from $z_b$ to the unique lift of $\gamma$
from $z_\omega$. This latter walk is precisely the second
part of the lift of $\omega\gamma$ from $z_b$. Comparing
endpoints gives
\[
z_\gamma^\lambda=z_{\omega\gamma}.
\]

We check that addition in $\Lambda$ corresponds to composition
of covering transformations. For $\mu\in\Lambda$, choose a
closed walk $\nu$ at $b$ with $c_\nu=\mu$. The preceding
formula gives
\[
(z_b^\lambda)^\mu=(z_\omega)^\mu=z_{\nu\omega}.
\]
Since $c_{\nu\omega}=\mu+\lambda=\lambda+\mu$,
Lemma~\ref{lem:walk-equivalence} identifies this last vertex
with $z_b^{\lambda+\mu}$. Covering transformations agreeing
at $z_b$ agree everywhere, by uniqueness of walk lifting.
Consequently,
\[
(z^\lambda)^\mu=z^{\lambda+\mu}.
\]
This identifies the additive group $\Lambda$ with the covering
group acting on the right.

Finally, 
$\Pi(\lambda)=\lambda$, because $\lambda$ already belongs to
$H_1(B;\R)$, the space onto which $\Pi$ projects.
By linearity of $\Pi$, $
\Phi(z_\gamma^\lambda)
=\Phi(z_{\omega\gamma})
=\Pi(\lambda+c_\gamma)
=\lambda+\Phi(z_\gamma)$.
Every vertex of $Z$ is $z_\gamma$ for some walk $\gamma$
starting at $b$. Therefore
\begin{equation}\label{eq:decktranslation}
\Phi(z^\lambda)=\Phi(z)+\lambda
\qquad \forall z\in V(Z),\ \forall\lambda\in\Lambda.
\end{equation}

In particular, $\Phi(z_b)=0$ and
$\Phi(z_b^\lambda)=\lambda$ for every $\lambda\in\Lambda$.
Thus $\Phi(V(Z))$ contains the origin and the integral cycle
lattice $H_1(B;\mathbb{Z})$. This lattice spans $H_1(B;\R)$   and hence $\Phi(V(Z))$ \textit{\textbf{affinely spans}} $H_1(B;\Z)$.

\section{Cycle spaces and stabilizers}\label{sec:cycles}

We use the right actions on chains and the stabilizer notation
introduced in Section~\ref{sec:preliminaries}.

\begin{lemma}\label{lem:fixed}
Let $q:X\to B$ be a regular cover of finite graphs, where $B$ is bridgeless
and $\beta(B)\geq2$. Set $N=\Deck(q)$ and $A=\Aut(X)$.
Let $W=H_1(X;\Q)^N$. Then
$\Fix_A(W)=N$ and $\Stab_A(W)={\bf N}_A(N)$.
In particular, $\Aut(B)$ acts faithfully
on $H_1(B;\Q)$.
\end{lemma}
\begin{proof}
Put $n=|N|$. A covering transformation fixing a vertex fixes
every dart leaving that vertex, by local injectivity of $q$.
It therefore fixes all neighbouring vertices, and connectivity
shows that it is the identity. Thus $N$ acts freely on vertices
and, by regularity, regularly on each vertex fibre.
It also acts regularly on each dart fibre: if two darts have
the same image, an element of $N$ takes the tail of the first
to the tail of the second, and local injectivity then forces
it to take the first dart to the second.

Define linear maps
$q^*:C_1(B;\Q)\to C_1(X;\Q)$ and
$q_*:C_1(X;\Q)\to C_1(B;\Q)$ by
\[
(q^*c)(\widetilde d)=c(q(\widetilde d)),
\qquad
(q_*w)(d)=
\sum_{\substack{\widetilde d\in D(X)\\q(\widetilde d)=d}}
w(\widetilde d).
\]
Here $c\in C_1(B;\Q)$ and $w\in C_1(X;\Q)$.
Both functions change sign under dart reversal.
If $c\in H_1(B;\Q)$, local bijectivity gives, for every $x\in V(X)$,
\[
\sum_{\widetilde d\in D_X(x)}(q^*c)(\widetilde d)
 =
\sum_{d\in D_B(q(x))}c(d)=0.
\]
Similarly, if $w\in H_1(X;\Q)$, then for every $v\in V(B)$,
\[
\sum_{d\in D_B(v)}(q_*w)(d)
 =
\sum_{\substack{x\in V(X)\\q(x)=v}}
\ \sum_{\widetilde d\in D_X(x)}w(\widetilde d)=0.
\]
Thus  $q^*\bigl(H_1(B;\Q)\bigr)\subseteq H_1(X;\Q)$ and $q_*\bigl(H_1(X;\Q)\bigr)\subseteq H_1(B;\Q)$.

Since $q(\widetilde d^g)=q(\widetilde d)$ for $g\in N$,
the image of $H_1(B;\Q)$ under $q^*$ lies in $H_1(X;\Q)^N=W$.
Conversely, if $w\in W$, then
$w(\widetilde d^g)=w^g(\widetilde d^g)=w(\widetilde d)$, for every $g\in N$;
so $w$ is constant on each dart fibre.
Each such fibre has $n$ elements, and consequently
\[
q_*(q^*c)=nc
\quad \forall c\in H_1(B;\Q),
\qquad
q^*(q_*w)=nw
\quad \forall w\in W.
\]
It follows that $q_*|_W:W\longrightarrow H_1(B;\Q)$
is an isomorphism with inverse $c\mapsto n^{-1}q^*c$.
In particular, $q^*$ also maps $H_1(B;\Q)$ bijectively onto $W$,
and $\dim W=\beta(B)$.

We now show that, for any two distinct darts $d,e$ of $B$
with the same tail, there exists $c\in H_1(B;\Q)$ such that
$c(d)\ne c(e)$. Since $B$ is bridgeless, there is a cycle containing the
edge of $d$. Orient it so that it traverses $d$. Its integral edge chain $c$, regarded as an
element of $H_1(B;\Q)$, satisfies
$c(d)=1$ and $c(e)\in\{0,-1\}$.
Indeed, the oriented cycle leaves their common vertex only along
$d$; it can traverse $e^{-1}$, but cannot traverse $e$.
This also covers cycles consisting of a loop or two parallel
edges. Thus elements of $H_1(B;\Q)$ distinguish distinct darts
with the same tail. Furthermore, for every dart $d$ there is
$c\in H_1(B;\Q)$ with $c(d)\ne0$, because every edge lies on a cycle.
By local bijectivity and pullback, both properties hold for
the elements of $W$ on the darts of $X$.

Set $J=\Fix_A(W)$. By definition of $W$, we have $N\leq J$.
For $j\in J$, $w\in W$ and $\widetilde d\in D(X)$,
\[
w(\widetilde d^j)=w^j(\widetilde d^j)=w(\widetilde d).
\]
Suppose that $j$ fixes a vertex $x$. The darts
$\widetilde d$ and $\widetilde d^j$ then have the same tail
for every $\widetilde d\in D_X(x)$.
Since $W$ distinguishes such darts, they are equal.
Hence $j$ fixes every dart leaving $x$ and every neighbour of $x$.
Repeating this argument along walks shows that $j$ fixes all
vertices and darts, so $j=1$.
Therefore $J$ acts freely on vertices.

There are also no edge inversions in $J$. Indeed, if
$\widetilde d^j=\widetilde d^{-1}$, then every $w\in W$ satisfies
\[
w(\widetilde d)
 =w(\widetilde d^j)
 =w(\widetilde d^{-1})
 =-w(\widetilde d).
\]
Over $\Q$, this forces $w(\widetilde d)=0$ for every $w\in W$,
contrary to the nonzero-value property established above.

Let $C=X/J$, and let $r:X\to C$ be the quotient projection.
Every dart orbit with tail $x^J$ has a representative leaving
$x$. This representative is unique: if
$\widetilde e=\widetilde d^j$ and both darts leave $x$, then
$x^j=x$, whence $j=1$.
Thus $r$ is locally bijective. Since $J$ acts regularly on
its vertex orbits, $r$ is a regular cover with covering group
$J$ and degree $|J|$. The absence of edge inversions ensures
that $C$ has no semiedges.

Since $N\leq J$ and $J$ fixes $W$ pointwise, we have
$H_1(X;\Q)^J=W=H_1(X;\Q)^N$.
Applying the invariant-space isomorphism proved above to
$r:X\to C$ gives
\[
\beta(C)=\dim H_1(X;\Q)^J=\dim W=\beta(B).
\]
The rank formula for the two covers now yields
\[
\beta(X)-1
 =|J|\bigl(\beta(C)-1\bigr)
 =|J|\bigl(\beta(B)-1\bigr)
 =|N|\bigl(\beta(B)-1\bigr).
\]
As $\beta(B)>1$, we obtain $|J|=|N|$.
Together with $N\leq J$, this proves $J=N$.

Finally, for every $a\in A$, we have
$\Fix_A(W)^a=\Fix_A(W^a)$ and
$W^a=H_1(X;\Q)^{N^a}$.
Both identities follow from
$(w^a)^{g^a}=(w^g)^a$, where $g^a=a^{-1}ga$.
If $W^a=W$, the first identity and $\Fix_A(W)=N$ imply
$N^a=N$. Conversely, if $N^a=N$, the second identity gives
$W^a=W$. Hence $\Stab_A(W)={\bf N}_A(N)$.
Taking $q$ to be the identity cover of $B$, so that $N=1$,
proves that $\Aut(B)$ acts faithfully on $H_1(B;\Q)$.
\end{proof}

\begin{lemma}\label{lem:lattice}
Let a finite group $A$ act on a free abelian group $\Lambda$ of
finite rank, written additively. Regard $\Lambda$ as a subgroup of
$\Lambda\otimes_{\Z}\Q$, with the induced $\Q$-linear action of $A$.
For $L\leq\Lambda$ and $m\in\Z$, write
$mL=\{m\ell:\ell\in L\}$.
Let $W$ be a $\Q$-linear subspace of $\Lambda\otimes_{\Z}\Q$
and put $S=W\cap\Lambda$. For every prime $p$ and all sufficiently
large nonnegative integers $s$, we have $\Stab_A(S+p^s\Lambda)=\Stab_A(W)$.
For every nonzero integer $m$ and every subgroup $L\leq\Lambda$,
one also has $\Stab_A(mL)=\Stab_A(L)$.
\end{lemma}

\begin{proof}
We first show that $S=W\cap\Lambda$ spans $W$ over $\Q$.
Choose a $\Q$-basis $w_1,\ldots,w_r$ of $W$.
Each $w_i$ is a rational linear combination of a $\Z$-basis
of $\Lambda$. Clearing denominators, there is a positive integer
$d$ such that $dw_i\in\Lambda$ for every $i$.
Since $dw_i\in W$, all these vectors belong to $S$.
They still span $W$ over $\Q$, proving the assertion.

Let $x\in\Lambda$ and $0\ne k\in\Z$ with $k(x+S)=0$ in the quotient group $\Lambda/S$.
Then $kx\in S\subseteq W$, and hence
$x=k^{-1}(kx)\in W$, because $W$ is a $\Q$-linear subspace.
Thus $x\in W\cap\Lambda=S$ and hence $\Lambda/S$ is torsion-free. 
Since $\Lambda/S$ is also finitely generated, it is free abelian.

Let $s$ be a nonnegative integer.
If $a\in\Stab_A(W)$, then $S^a=(W\cap\Lambda)^a=W^a\cap\Lambda^a=S$.
Moreover, $(p^s\Lambda)^a=p^s\Lambda$, because $a$ acts
by an automorphism of $\Lambda$. Consequently, $(S+p^s\Lambda)^a=S+p^s\Lambda$, and
$\Stab_A(W)\leq\Stab_A(S+p^s\Lambda)$, for every $s\ge 0$.
Now fix $a\in A\setminus\Stab_A(W)$.
There exists $x_a\in S$ with $x_a^a\notin S$.
Otherwise $S^a\subseteq S$, and taking rational spans would give
$W^a\subseteq W$. Since $a$ is invertible and $W$ is
finite-dimensional, this would imply $W^a=W$. Thus $a\in \Stab_A(W)$, a contradiction.
Choose a $\Z$-basis $\overline e_1,\ldots,\overline e_t$
of $\Lambda/S$, and write
\[
x_a^a+S=\sum_{i=1}^t m_i\overline e_i,
\qquad m_i\in\Z.
\]
This vector is nonzero, so some coordinate $m_j$ is nonzero.
Choose a nonnegative integer $s_a$ such that
$p^{s_a}>|m_j|$. For every $s\geq s_a$, the integer $m_j$
is not divisible by $p^s$. Therefore
\[
x_a^a+S\notin p^s(\Lambda/S).
\]
The image of $S+p^s\Lambda$ under the quotient map
$\Lambda\to\Lambda/S$ is precisely $p^s(\Lambda/S)$.
It follows that $x_a^a\notin S+p^s\Lambda$.
On the other hand, $x_a\in S\subseteq S+p^s\Lambda$, so $a$ does not
stabilize $S+p^s\Lambda$ whenever $s\geq s_a$.
There are only finitely many elements of
$A\setminus\Stab_A(W)$. Hence we can choose a common bound $s_0$
such that none of them stabilizes $S+p^s\Lambda$ for $s\geq s_0$.
Together with the previously proved inclusion, this gives
$\Stab_A(S+p^s\Lambda)=\Stab_A(W)$, for every $s\geq s_0$.

Finally, let $L\leq\Lambda$ and $0\ne m\in\Z$.
For every $a\in A$, we have $(mL)^a=m(L^a)$.
Multiplication by $m$ is injective on the torsion-free group
$\Lambda$. Thus $m(L^a)=mL$ if and only if $L^a=L$. Therefore, $\Stab_A(mL)=\Stab_A(L)$.
\end{proof}

\section{Automorphisms of abelian covers}\label{sec:abelian}

Let $B$ be finite, let $q:Z\to B$ be its maximal abelian cover,
and retain the notation $\Lambda$ and $\Phi$ from
Subsection~\ref{subsec:placement}. 
.

\begin{theorem}[{See~\cite[Theorem~3.3]{KS}, or \cite[Theorem~11.2(1) and Section~12]{Sunada}}]\label{thm:sunada}
For every $\alpha\in\Aut(Z)$ there exist an orthogonal linear
transformation $U_\alpha$ of $H_1(B;\R)$ and a vector
$b_\alpha\in H_1(B;\R)$ such that
\begin{equation}\label{eq:sunada}
\Phi(z^\alpha)=\Phi(z)^{U_\alpha}+b_\alpha,
\qquad \hbox{ for every }z\in V(Z),
\end{equation}
where $v^{U_\alpha}$ denotes the image of $v$ under $U_\alpha$.
\end{theorem}
Since $\Phi(V(Z))$ affinely
spans $H_1(B;\R)$, the linear map $U_\alpha$ and the vector
$b_\alpha$ are uniquely determined. Our right-action convention gives
\[
U_{\alpha\beta}=U_\alpha U_\beta,
\qquad b_{\alpha\beta}=b_\alpha^{U_\beta}+b_\beta.
\]
Thus~\eqref{eq:sunada} defines a homomorphism from $\Aut(Z)$
to the group of Euclidean isometries of $H_1(B;\Z)$.

We explain how the formulation above follows from~\cite{KS,Sunada}. For the maximal abelian cover,
their construction in~\cite[Section~2.3]{KS} assigns to
$z_\gamma$, where $\gamma=(d_1,\ldots,d_k)$, the unique vector
$v\in H_1(B;\R)$ satisfying
\[
\langle v,h\rangle=\sum_{i=1}^k h(d_i)
\qquad \hbox{for every }h\in H_1(B;\R).
\]
Their scalar product on edge functions is one half of the sum
over all darts, and therefore agrees with our scalar product
using one orientation of each edge. By the definition of
$c_\gamma$ and orthogonal projection,
$\sum_{i} h(d_i)
=\langle c_\gamma,h\rangle
=\langle\Pi(c_\gamma),h\rangle$.
Thus their standard realization is precisely
$\Phi(z_\gamma)=\Pi(c_\gamma)$.

By~\cite[Theorem~3.3]{KS}, every $\alpha\in\Aut(Z)$ is
represented on this realization by a Euclidean isometry.
Writing this isometry as $v\mapsto v^{U_\alpha}+b_\alpha$
gives~\eqref{eq:sunada}. Here $U_\alpha$ is orthogonal, meaning
that $\langle x^{U_\alpha},y^{U_\alpha}\rangle
=\langle x,y\rangle$, for every $x,y\in H_1(B;\R)$.

\begin{proof}[Proof of Theorem~$\ref{thm:maximal}$]
We first prove that $\Phi$ is injective on vertices. Suppose
$\Phi(z_\gamma)=\Phi(z_\eta)$, and put $c=c_\gamma-c_\eta$.
Since $\Pi(c)=0$, equation~\eqref{eq:orthogonal} gives
a real-valued function $u$ on $V(B)$ such that
$c=\partial^*u$. Thus, on an edge directed from $x$ to $y$,
$c(e)=u(y)-u(x)$. These differences are integral, so connectivity
allows us to add a constant to $u$ and assume that $u$ is integer-valued.
If $v,w$ are the endpoints of $\gamma,\eta$, then, by~\eqref{eq:1}, we have
\begin{equation}\label{eq:2}
\partial c=\delta_v-\delta_w.
\end{equation}
If $u$ is nonconstant, choose an integer $k$ with
$\min u<k\leq\max u$, and set $A_k=\{x:u(x)\geq k\}$.
Summing $\partial c$ over the nonempty proper set $A_k$ (with parallel edges counted separately) and using~\eqref{eq:2}, we obtain
\[
\mathbf1_{A_k}(v)-\mathbf1_{A_k}(w)
 =\sum_{\substack{\{x,y\}\in E(B)\\x\in A_k,\ y\notin A_k}}
       \bigl(u(x)-u(y)\bigr).
\]
Each term on the right is a positive integer, whereas the left
side is at most one. Connectivity makes the sum nonempty, so
exactly one edge crosses the cut. This contradicts bridgelessness.
Hence $u$ is constant and $c=0$. Now~\eqref{eq:2} gives $v=w$, and
Lemma~\ref{lem:walk-equivalence} yields $z_\gamma=z_\eta$. This concludes the proof that $\Phi$ is injective on verticess.

The graph $Z$ is simple. Otherwise it would contain a
nonbacktracking closed walk of length one or two. Its projection
to $B$ would still be nonbacktracking and would have a nonzero
integral edge chain, whereas every closed walk in $Z$ projects
to a walk with zero integral edge chain.
Since $Z$ is simple, an automorphism fixing every vertex also
fixes every dart. This observation is needed because our graph
automorphisms act on both vertices and darts.
Consequently, injectivity of $\Phi$ on vertices makes the
isometry representation $\alpha\mapsto(U_\alpha,b_\alpha)$
in~\eqref{eq:sunada} faithful.

Let $T$ be the kernel of the linear-part homomorphism
$\alpha\mapsto U_\alpha$, that is, $T$ consists of all automorphisms $\alpha\in \Aut(Z)$ with $U_\alpha$ the identity. Then $T\trianglelefteq\Aut(Z)$ is
abelian and torsion-free, and~\eqref{eq:decktranslation} gives
$\Lambda\leq T$. A nonidentity translation fixes no vertex.
Fix $z_0\in V(Z)$. If $q(z_0^{t_1})=q(z_0^{t_2})$ for
$t_1,t_2\in T$, then $z_0^{t_1}=z_0^{t_2\lambda}$ for some
$\lambda\in\Lambda$. Thus the translation $t_2\lambda t_1^{-1}$
fixes $z_0$ and is trivial, giving $t_1\Lambda=t_2\Lambda$.
The map
$T/\Lambda\longrightarrow V(B)$ defined by
$t\Lambda\longmapsto q(z_0^t)$
is therefore injective, and hence $k=[T:\Lambda]\leq|V(B)|$.
Writing $r=\beta(B)$, it follows that $T\cong\Z^r$, because $H_1(B;\Z)=\Lambda$ has rank $r$.

Translations have no edge inversions, since a translation
interchanging two endpoints would have its square fix a vertex.
Hence $C=Z/T$ is a finite graph, $Z\to C$ is a regular cover,
and $B=Z/\Lambda\to C$ has degree $k$. 

We claim there there exists a group epimorphism $\pi_1(C)\to T\cong\Z^r$.
To see this epimorphism, fix $z_0\in V(Z)$ and let
$c_0$ be its image in $C$. For a closed walk $\gamma$ at $c_0$,
its lift from $z_0$ ends at $z_0^{t_\gamma}$ for a unique
$t_\gamma\in T$. Inserting or deleting immediate backtracking
does not change this endpoint. Moreover, lifting concatenations
gives
\[
t_{\gamma\eta}=t_\eta t_\gamma=t_\gamma t_\eta,
\]
where the second equality holds because $T$ is abelian.
Thus $[\gamma]\mapsto t_\gamma$ defines a homomorphism
$\pi_1(C,c_0)\to T$.
It is surjective: for every $t\in T$, connectivity provides
a walk in $Z$ from $z_0$ to $z_0^t$, whose projection is a
closed walk at $c_0$ mapping to $t$.

The epimorphism
$\pi_1(C)\to T\cong\Z^r$ gives $\beta(C)\geq r$.
Applying~\eqref{eq:rank} (with $B$ replaced by $C$ and $X$ replaced by $B$) yields
\[
r-1=k\bigl(\beta(C)-1\bigr)\geq k(r-1).
\]
Since $r>1$, we have $k=1$ and $T=\Lambda$.
As $T$ is the kernel of the homomorphism
$\alpha\mapsto U_\alpha$, it is normal in $\Aut(Z)$.
Hence $\Lambda\trianglelefteq\Aut(Z)$, so every
$\alpha\in\Aut(Z)$ permutes the $\Lambda$-orbits on vertices
and darts. These orbits are precisely the fibres of $q:Z\to B$.
Consequently, the rule
\[
q(z)^{\bar\alpha}=q(z^\alpha)
\]
defines an automorphism $\bar\alpha$ of $B$, where $z$ ranges
over the vertices and darts of $Z$.
Thus every automorphism of $Z$ projects to $B$.

Conversely, every automorphism
of $B$ lifts, because $F'$ is characteristic in $F$. The kernel
of projection is $\Lambda$, proving the assertion.
\end{proof}

\begin{proposition}\label{prop:finite}
Let $B$ be finite and bridgeless, with $\beta(B)\geq2$, and let
$Z\to B$ be its maximal abelian cover with covering group
$\Lambda$. If $L_0\leq\Lambda$ has finite index and $m$ is an
integer with $m>8|V(B)|$, then every automorphism of
$Y=Z/mL_0$
projects to $B$. Its image in $\Aut(B)$ is 
$\Stab_{\Aut(B)}(L_0)$.
\end{proposition}

\begin{proof}
Set $n=|V(B)|$, $r=\beta(B)$ and $R=8n$. Choose compatible base
vertices $z\in V(Z)$, $y\in V(Y)$ and $b\in V(B)$, meaning that
$z$ maps to $y$ and $y$ maps to $b$, and put $F=\pi_1(B,b)$.
The covering maps identify
\[
\pi_1(Z,z)=F',\qquad
\pi_1(Y,y)=P=\ab^{-1}(mL_0),\qquad F'\leq P\leq F.
\]
Choose a spanning tree of $B$ and the associated free basis
$a_1,\ldots,a_r$ of $F$, with each generator represented by a
walk of length at most $2n-1$ (see the comment after the proof of Lemma~\ref{lem:walk-equivalence}). Their integral edge chains form a
$\Z$-basis of $\Lambda=H_1(B;\Z)$, in which coordinates are given
by signed traversals of the edges outside the spanning tree.

Define $K(Y,y)$ to be the subgroup of $\pi_1(Y,y)=P$ generated
by all $[\tau w\tau^{-1}]$, where $\tau$ is a walk starting at
$y$ and $w$ is a closed walk of length at most $R$ based at its
endpoint. There is no bound on the length of $\tau$.
For any closed walk $h$ at $y$, we have
\[
[\tau w\tau^{-1}]^{[h]}
 =[(h^{-1}\tau)w(h^{-1}\tau)^{-1}].
\]
Thus $K(Y,y)$ is normal in $\pi_1(Y,y)$. We claim that
\begin{equation}\label{eq:shortwalks}
K(Y,y)=F'.
\end{equation}

The projection of $\tau w\tau^{-1}$ represents an element of
$P$, so its integral edge chain belongs to $mL_0\subseteq m\Lambda$.
The contributions from $\tau$ and $\tau^{-1}$ cancel, so this
chain equals the integral edge chain of the projection of $w$.
Each coordinate in the chosen basis therefore has absolute value at most
$R<m$ and is divisible by $m$ (because it lies in $m\Lambda$), so all coordinates vanish.
Thus, every generator of $K(Y,y)$ lies in $F'$, proving one inclusion.
Conversely, $F'$ is the normal closure in $F$ of the generator
commutators $[a_i,a_j]$: quotienting by them gives the free abelian
group on $a_1,\ldots,a_r$. Each commutator has a representative
of length at most $4(2n-1)<R$. For $f\in F$, lift a representative
of $f^{-1}$ from $y$ to a walk $\tau$. The commutator lifts from the
endpoint of $\tau$ to a closed walk $w$, since its integral edge
chain is zero and $Y\to B$ is an abelian cover. Hence
$\tau w\tau^{-1}$ represents an element of $K(Y,y)$ projecting
to $f^{-1}[a_i,a_j]f=[a_i,a_j]^f$.
These elements generate $F'$, proving
\eqref{eq:shortwalks}.

If $\sigma\in\Aut(Y)$, the map $[\gamma]\mapsto[\gamma^\sigma]$
is an isomorphism from $\pi_1(Y,y)$ to $\pi_1(Y,y^\sigma)$
and sends $K(Y,y)$ onto $K(Y,y^\sigma)$.
Choose a walk $\delta$ from $y$ to $y^\sigma$.
Changing the basepoint back to $y$ sends a generator
$[\tau w\tau^{-1}]$ to
$[(\delta\tau)w(\delta\tau)^{-1}]$, and hence sends
$K(Y,y^\sigma)$ onto $K(Y,y)$.
Consequently, the automorphism of $P=\pi_1(Y,y)$ given by
\[
[\gamma]\longmapsto[\delta\gamma^\sigma\delta^{-1}]
\]
preserves $F'$. The lifting criterion recalled in
Subsection~\ref{subsec:fundamental}, applied to the cover
$Z\to Y$ corresponding to $F'\leq P=\pi_1(Y,y)$,
gives a lift $\widehat\sigma\in\Aut(Z)$.

By Theorem~\ref{thm:maximal}, $\widehat\sigma$ projects to some
$a\in\Aut(B)$. If $\rho:Z\to Y$ and $q:Y\to B$ are the
coverings, then, for every vertex or dart $z$ of $Z$,
\[
q\bigl(\rho(z)^\sigma\bigr)
 =q\bigl(\rho(z^{\widehat\sigma})\bigr)
 =q\bigl(\rho(z)\bigr)^a.
\]
Surjectivity of $\rho$ gives $q(y^\sigma)=q(y)^a$ for every
vertex or dart $y$ of $Y$, so $\sigma$ projects to $B$.
Finally, by~\eqref{eq:lifting}, an automorphism of $B$
lifts to $Y$ precisely when it preserves $mL_0$.
By the last assertion of Lemma~\ref{lem:lattice}, this is
equivalent to preserving $L_0$. This identifies the image
of $\Aut(Y)$.
\end{proof}

\section{The construction}\label{sec:construction}

\begin{lemma}\label{lem:bridges}
Let $\Gamma$ be finite, with minimum valency at least two and
$\beta(\Gamma)\geq2$. For every prime $p$, the mod-$p$ homology cover of $\Gamma$
is bridgeless.
\end{lemma}

\begin{proof}
Let $\Gamma_1\to\Gamma$ be the cover with covering group
$A=H_1(\Gamma;\Fp)$, corresponding to $F'F^p$ in
$F=\pi_1(\Gamma)$. Lifts of nonbridge edges lie on cycles,
since a finite cover of a cycle is a disjoint union of cycles.

Suppose that an edge $e$ separates $\Gamma$ into $U$ and $V$.
Both components have positive cycle rank: a tree component would
have a vertex of valency one in $\Gamma$. Write
\[
A=A_U\oplus A_V,
\qquad A_U=H_1(U;\Fp),\quad A_V=H_1(V;\Fp).
\]
The inclusions of $U$ and $V$ into $\Gamma$ identify $A_U$ and
$A_V$ with the displayed subgroups of $A$.
The components above $U$ are indexed by the cosets of $A_U$ in
$A$, and those above $V$ by the cosets of $A_V$. Indeed, lifting
walks within a component changes its covering coordinate by exactly
the image of that component's fundamental group.
Choose one lift of $e$ and label it by $0\in A$, with the
components at its endpoints labelled $A_U$ and $A_V$.
By equivariance, the lift labelled $a\in A$ joins the components
$A_U+a$ and $A_V+a$. As $A=A_U\oplus A_V$, each pair of
components is joined by exactly one lift of $e$.

Contracting these components gives the complete bipartite graph
$K_{|A_V|,|A_U|}$, whose two parts have sizes $|A_V|$ and $|A_U|$,
both at least $p$. Every edge of this graph has an
alternative path between its endpoints. Expanding the contracted
components gives an alternative path for each lift of $e$, so
none is a bridge. Thus $\Gamma_1$ is bridgeless.
\end{proof}

\begin{proof}[Proof of Theorem~$\ref{thm:main}$]
Assume first that $\Gamma$ is bridgeless. By
Lemma~\ref{lem:fixed}, its automorphism group acts faithfully on
$H_1(\Gamma;\Z)$. Theorem~6 of Poto\v{c}nik--Spiga~\cite{PS}
gives a finite regular cover $X\to\Gamma$ with $p$-group covering
group $N$, such that $G$ is exactly the subgroup of
$\Aut(\Gamma)$ that lifts. If $A=\Aut(X)$ and $H$ is the full
lift of $G$, then
\[
H={\bf N}_A(N),\qquad H/N\cong G.
\]
The graph $X$ is bridgeless, since every edge lies above a cycle
of $\Gamma$ and therefore lies on a cycle. Moreover,
$\beta(X)-1=|N|(\beta(\Gamma)-1)>0$.

Set $\Lambda=H_1(X;\Z)$, $W=H_1(X;\Q)^N$ and $S=W\cap\Lambda$.
Lemmas~\ref{lem:fixed} and~\ref{lem:lattice} give, for a sufficiently
large nonnegative integer $s$,
\[
\Stab_A(S+p^s\Lambda)=H.
\]
Choose a nonnegative integer $t$ with $p^t>8|V(X)|$, and put $L=p^t(S+p^s\Lambda)$.
Since $p^{s+t}\Lambda\leq L$, the quotient
$D=\Lambda/L$ is a finite abelian $p$-group.
Let $Z_X$ be the maximal abelian cover of $X$ and set $Y=Z_X/L$.
Applying Proposition~\ref{prop:finite} with $B=X$,
$L_0=S+p^s\Lambda$ and $m=p^t$, we see that every
automorphism of $Y$ projects to $X$, and that the image
of the resulting homomorphism is
$\Stab_A(S+p^s\Lambda)=H$. Hence
\begin{equation}\label{eq:extension}
1\longrightarrow D\longrightarrow\Aut(Y)
 \longrightarrow H\longrightarrow1.
\end{equation}

Let $E$ be the inverse image of $N$ under~\eqref{eq:extension}.
Every element of $E$ preserves each fibre of the composite
$Y\to\Gamma$. If an element of $E$ fixes a vertex of $Y$, its
image in $N$ fixes the corresponding vertex of $X$ and is therefore
trivial; the element then lies in $D$ and is also trivial.
Thus $E$ acts freely on every composite fibre. Its order is
$|D||N|$, equal to the size of each such fibre, so this action is
regular. The composite is therefore a regular cover with covering
group $E$, a finite $p$-group. Every automorphism of $Y$ projects
successively to $H$ and $G$, and every element of $G$ lifts through
both covers. Equivalently,
\[
\Aut(Y)/E\cong H/N\cong G.
\]

For arbitrary $\Gamma$, let $\Gamma_1\to\Gamma$ be its mod-$p$
homology cover. It is finite and bridgeless by
Lemma~\ref{lem:bridges}, and~\eqref{eq:rank} gives
$\beta(\Gamma_1)\geq2$. Every automorphism of $\Gamma$ lifts,
since $F'F^p$ is characteristic in $F=\pi_1(\Gamma)$.
Let $G_1$ be the full lift of $G$ and apply the bridgeless case
to $(\Gamma_1,G_1)$. This gives a finite regular cover
$Y\to\Gamma_1$ whose full automorphism group is the full lift
of $G_1$. Since $G_1$ contains the covering group of
$\Gamma_1\to\Gamma$, the same inverse-image argument shows that
$Y\to\Gamma$ is regular, with $p$-group covering group.
Every automorphism of $Y$ projects to $G$, and all elements of
$G$ lift. This completes the proof.
\end{proof}
\section*{Declaration on the use of artificial intelligence}

The authors used ChatGPT to assist with editing the manuscript
and to identify the relevance of Sunada's work to the arguments
developed in this paper. The authors take full responsibility
for the mathematical content and the final text.

\end{document}